\documentclass{article}
\usepackage[utf8]{inputenc}
\usepackage{hyperref} 
\usepackage{enumerate}
\usepackage[dvipsnames]{xcolor}
\usepackage{graphicx} 
\usepackage{textcomp} 
\usepackage{adjustbox}
\usepackage{amsmath}
\usepackage{amssymb}
\usepackage{mathrsfs}
\usepackage{amsthm}

\newtheorem{algorithm}{Algorithm}
\newtheorem{theorem}{Theorem}
\newtheorem{lemma}{Lemma}
\newtheorem{corollary}{Corollary}
\newtheorem{remark}{Remark}

\newcommand{\wt}{wt}

\RequirePackage{tikz}
\makeatletter
\def\tikzoverlay{%
    \pgfutil@ifnextchar[{\tikzoverlay@opt}{\tikzoveraly@opt[]}%
}
\def\tikzoverlay@opt[#1]#2{%
    \begin{tikzpicture}
        \node[anchor=south west, inner sep=0] (image) at (0,0) {\includegraphics[#1]{#2}};
        \newdimen\nmd@tikzoverlaywidth
        \pgfextractx{\nmd@tikzoverlaywidth}{\pgfpointanchor{image}{south east}}
        \begin{scope}
          \tikzset{x=0.01\nmd@tikzoverlaywidth}
          \tikzset{y=0.01\nmd@tikzoverlaywidth}
}
\def\endtikzoverlay{%
    \end{scope}
    \end{tikzpicture}
}
\def\tikzoverlayabs{%
    \pgfutil@ifnextchar[{\tikzoverlayabs@opt}{\tikzoveralyabs@opt[]}%
}
\def\tikzoverlayabs@opt[#1]#2{%
    \begin{tikzpicture}
        \node[anchor=south west, inner sep=0] (image) at (0,0) {\includegraphics[#1]{#2}};
        \begin{scope}
          \tikzset{x=(image.south east)}
          \tikzset{y=(image.north west)}
}
\def\endtikzoverlayabs{%
    \end{scope}
    \end{tikzpicture}
}
\makeatother

\title{A Computational Approach to Counting the Number of Components of Surfaces}
\author{Chaeryn Lee}
\date{}
\begin{document}

\maketitle

\begin{abstract}
This paper describes an algorithm that attempts to find the count of connected surfaces by genus of a given 3-manifold. We first utilize tools from Agol, Hass and Thurston that count the number of orbits in a pseudogroup consisting of a set of integers and a collection of bijections defined on its subsets in order to count the number of components of a given surface. Using this method and the structure of isotopy classes of incompressible surfaces introduced by Tollefson, we present an algorithm that computes a description for the count of connected surfaces of a 3-manifold.

Applying our algorithm, we provide an explanation for the count of connected surfaces of the 3-manifold $o9_{41176}$ which is equal to the Euler totient function $+ 1$ for genus $>2$. $o9_{41176}$ is a 3-manifold that was conjectured by Dunfield, Garoufalidis and Rubinstein to have an irregular count of connected surfaces with no corresponding Lambert series. By proving this conjecture our result establishes the existence of 3-manifolds with irregular counts of connected surfaces. 
\end{abstract}

\section{Introduction}
Listing and counting the number of essential surfaces provides a useful framework for studying the structure and properties of 3-manifolds. For a 3-manifold $M$, let $b_M(n)$ be the number of isotopy classes of embedded, closed, orientable, essential surfaces with Euler characteristic $n$. We can also consider the count of connected surfaces specifically. Define $a_M(g)$ as the number of isotopy classes of closed, connected, orientable surfaces of genus $g$ in $M$. Since closed, connected, orientable surfaces of Euler characteristic $-2n$ have genus $g = n + 1$ we may adjust $a_M(g)$ and define $\tilde{a}_M(n) = a_M(n + 1)$ so that the count starts from surfaces of genus 2. 

In~\cite{Dunfield_2022} it was shown that $b_M(n)$ has a certain quasi-polynomial structure. If $M$ is compact, orientable, irreducible, $\partial$-irreducible, atoroidal, acylindrical and does not contain any closed, nonorientable, essential surfaces, then the corresponding generating function $B_M(x) = \sum_{n=1}^{\infty} b_M(-2n) x^n$ is short. 

Patterns for $a_M(g)$ remain mostly mysterious. Results are known for some simple patterns of $a_M(g)$. For manifolds such as exteriors of 2-bridge knots $a_M(g) = 0$ for all $g$ ~\cite{Hatcher1985Incompressible} while for others $a_M(g) = 0$ whenever $g$ is sufficiently large ~\cite{baker2004knots}. In Section 8 of~\cite{Dunfield_2022} patterns of $\tilde{a}_M(n)$ for a selection of $4330$ manifolds were conjectured by computing the first $20$ values of $\tilde{a}_M(n)$. There were $54$ patterns of $\tilde{a}_M(n)$ that were conjectured to be regular and provided with the corresponding Lambert series $LA_M(x) = \sum\limits_{n=1}^{\infty} \tilde{a}_M(n) \frac{x^n}{1 - x^n}$ while $40$ patterns were conjectured to be irregular with no known structure. One regular pattern was proved in~\cite{lee2021essentialsurfacesexteriork13n586} where it was shown that for the exterior $B$ of the knot $K13n586$, $\tilde{a}_B(n) = \phi(n)$, $n > 1$ where $\phi(n)$ is the Euler totient function. 

In this paper, we adopt a computational approach that expands on the methods used in~\cite{lee2021essentialsurfacesexteriork13n586} and present an algorithm that attempts to provide a description for $\tilde{a}_M(n)$. Applying this algorithm to a variety of manifolds, we find this count for the 3-manifold $o9_{41176}$. $o9_{41176}$ is a 3-manifold found in the census of orientable hyperbolic 3-manifolds from~\cite{burton2014cuspedhyperboliccensuscomplete} that have ideal triangulations with at most 9 tetrahedra whose boundary is a single torus and $H_2(M;\mathbb{F}_2) = 0$. The manifold $o9_{41176}$ was believed to have an irregular $\tilde{a}_M(n)$ in~\cite{Dunfield_2022}. Despite this, using our method we show the following:

\begin{theorem}
\label{main_thorem}
For the 3-manifold $M = o9_{41176}$, $\tilde{a}_M(1) = 5$ and $\tilde{a}_M(n) = \phi(n) + 1$ if  $n > 1$ where $\phi(n)$ is the Euler totient function.
\end{theorem}

\noindent
The manifold $o9_{41176}$ is the first manifold where $\tilde{a}_M(n)$ has been proven to be irregular. The $+1$ arises from a certain normal surface $xF+yG$, a normal sum of $x$ copies of surface $F$ and $y$ copies of surface $G$, so that $xF+yG$ is connected if and only if $x = 1$. Further details are provided in Section~\ref{section_app}. 

Based on this observation we conjecture that other manifolds whose count of connected surfaces were speculated to be irregular in~\cite{lee2021essentialsurfacesexteriork13n586} could also have $\tilde{a}_M(n)$ as the sum of a regular series and a constant. A lot of patterns of irregular $\tilde{a}_M(n)$ are extremely complicated and this phenomenon alone will not be enough to explain all of them. However, there are indeed manifolds other than $o9_{41176}$ that show similar behavior. For instance, the first $20$ values of $\tilde{a}_M(n)$ of the manifold $t_{12071}$ are equal to $4\phi(n) + 4$ if $n > 1$ except the first value. We conjecture that for $M = t_{12071}$, $\tilde{a}_M(1) = 10$ and $\tilde{a}_M(n) = 4\phi(n) + 4$ if  $n > 1$. 

In Section 2, we first introduce basic tools from normal surface theory and explain the structure of normal surfaces of a 3-manifold $M$ via its least weight complex $\mathcal{LW}_\mathcal{T}$. Next, in order to determine whether a normal surface is connected or not we aim to count its number of components. Following the work of ~\cite{agol2004computationalcomplexityknotgenus} we convert the problem of counting the number of components of a normal surface into counting the number of orbits of a pseudogroup which is defined by a collection of pairings acting on a finite interval of integers $[1, N]$. Then in Section 3 we extend the theory of pseudogroups to a continuous setting which is necessary to adapt them for computational practice. An arbitrary normal surface of $M$ can be written as a general normal sum of the fundamental surfaces of $M$ according to the theory of Haken. Hence an arbitrary normal surface is determined by the number of copies of each fundamental surface which we would like to set as an indeterminate. This in turn motivates us to define pseudogroups whose pairings and intervals are defined with polynomials. In Section 4, we explain the actual algorithms in detail and then present applications of our algorithm to prove Theorem~\ref{main_thorem} in Section 5.

\section{Background}

\subsection{Normal Surface Theory}
We first review some normal surface theory following the work in~\cite{ojm/1200786486}. Let $M$ be a $3$-manifold with a triangulation $\mathcal{T}$. 
An \textit{elementary disk} $E$ in a tetrahedron $\Delta$ of $\mathcal{T}$ is a properly embedded disk that meets each edge of $\Delta$ in at most one point and each face of $\Delta$ in at most one line. 
A surface is said to be \textit{normal} if it is in general position with the 1-skeleton $\mathcal{T}^{(1)}$ of $\mathcal{T}$ and meets each tetrahedron only in elementary disks. 
We follow the convention that if $E \cap \mathcal{T}^{(1)}$ is a planar set then $E$ is planar and if not then $E$ is the cone $b \ast \partial E$ where $b$ is the centroid of the 3-simplex $\Delta$ spanned by $E \cap \mathcal{T}^{(1)}$. Elementary disks and hence normal surfaces are uniquely determined by their intersection points with $\mathcal{T}^{(1)}$.
A \textit{normal isotopy} of $M$ is an isotopy that leaves every simplex of $\mathcal{T}$ invariant.
There are exactly 7 normal isotopy classes of elementary disks: four triangles that each cut off a vertex and three quadrilaterals that separate the three pairs of disjoint edges.
We call such normal isotopy classes the \textit{disk types} of a tetrahedron.
Similarly, the normal isotopy classes of arcs t from the intersection of elementary disks and each $2$-face of $\Delta$ are called the \textit{arc types}.

\begin{figure}
	\centering
    \includegraphics[width=\textwidth]{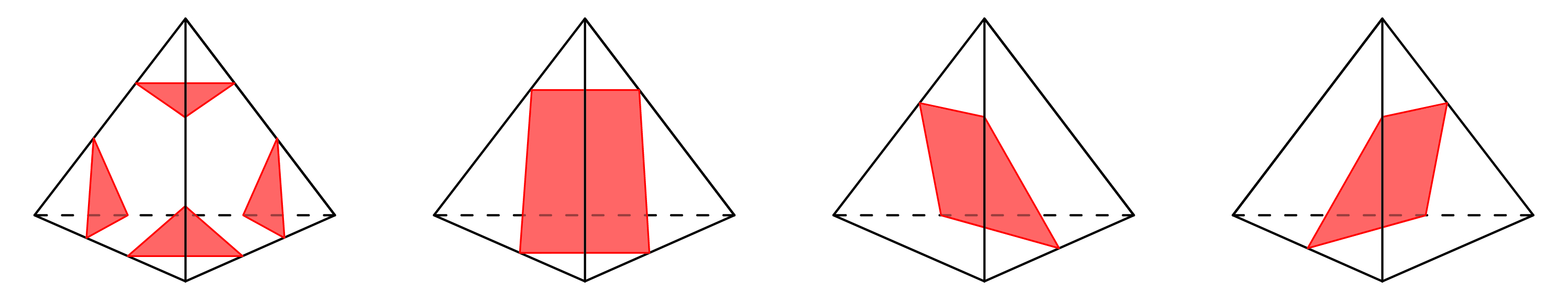}
	\caption{The 7 disk types.}
	\label{disktypes}
\end{figure}

The following demonstrates the generality of normal surfaces. 

\begin{theorem}[\cite{JACO1984195} Theorem 1.2, see Theorem 5.2.14 in \cite{Schultens2014IntroductionT3} for proof]\label{allsurface_iso_normal}
    Let $M$ be irreducible and let $S$ be a closed, incompressible surface in $M$. For any given triangulation $\mathcal{T}$ there is a normal surface $\mathscr{S}$ isotopic to $S$. 
\end{theorem}

The significance of understanding normal surfaces is that they can be expressed uniquely as a tuple of non-negative numbers.
Fix an ordering $d_1, d_2, \dots, d_{7t}$ on all disk types in $\mathcal{T}$ ($t$ is the number of tetrahedra in $\mathcal{T}$). To a normal surface $F$ we can assign a $7t$-tuple $\overrightarrow{F} = (x_1, x_2, \dots, x_{7t})$ where $x_i$ is the number of elementary disk types of type $d_i$ in $F$. $\overrightarrow{F}$ is called the \textit{normal coordinate} of $F$.
Any normal surface is uniquely determined by its normal coordinate up to normal isotopy.

Now let $\overrightarrow{x} = (x_1, x_2, \dots, x_{7t})$ be some $7t$-tuple of non-negative integers. For $\overrightarrow{x}$ to correspond to a normal surface it must satisfy the following two constraints. First, in order for it to be possible to realize $F$ inside a given tetrahedron, there must be at most one quadrilateral disk type in each tetrahedron of $\mathcal{T}$. Moreover, for two tetrahedra glued along a common $2$-face, the number of incident elementary disks on both sides must match up to form a surface. For a given arc type in a $2$-face of $\mathcal{T}$ and a tetrahedron on which this $2$-face lies on, there are exactly two disk types that contribute to that given arc type. Hence, for each arc type of a $2$-face, the sum of the number of disk types that contribute to that arc type on both sides must be equal. These constraints can be expressed as a system of \textit{matching equations}.
\begin{itemize}
    \item $x_i + x_j = x_k + x_l$
    \item $0 \leq x_i$ $(0 \leq i \leq 7t)$ 
\end{itemize}
We have one equation per arc type in $\mathcal{T}^{(2)}$. All non-negative solutions to the matching equations form a linear cone $\mathcal{S}_\mathcal{T} \subset \mathbb{R}^{7t}$ called the \textit{normal solution space}. 

We can `normalize' this normal solution space by an important property of normal surfaces. The \textit{weight} of a normal surface $F$ is the number of intersections of $F$ and $\mathcal{T}^{(1)}$. We can define the weight function $\wt \colon \mathbb{R}^{7t} \to \mathbb{R}$ in the following way. Each vertex of a disk type $d_i$ lies on an edge in $\mathcal{T}^{(1)}$. Take $c_i$ to be the sum of the reciprocals of the valences of those edges. Define $\wt(\overrightarrow{x}) = \sum_{i} c_i x_i$. For a normal coordinate $\overrightarrow{F}$ of a surface $F$, $\wt(\overrightarrow{F})$ is assigned the weight of $F$. By scaling the normal solution space we obtain the \textit{projective solution space} $\mathcal{P}_\mathcal{T} = \{ \overrightarrow{x} \in \mathcal{S}_\mathcal{T} | \wt(\overrightarrow{x}) = 1\}$. The \textit{projective normal class} $\overrightarrow{F}^*$ of a normal surface $F$ is the image of its normal coordinate under the projection $\mathcal{S}_\mathcal{T} \to \mathcal{P}_\mathcal{T}$, $\overrightarrow{F}^* = \frac{\overrightarrow{F}}{\wt(\overrightarrow{F})}$. 

A normal coordinate or projective normal class $\overrightarrow{x}$ is said to be \textit{admissible} if the corresponding normal surface has at most one nonzero quadrilateral disk type in every tetrahedron. There is a one-to-one correspondence between all admissible solutions in $\mathcal{S}_\mathcal{T}$ and normal surfaces in $M$.

The \textit{carrier} $C_F$ of a normal surface $F$ is the unique minimal face of $\mathcal{P}_\mathcal{T}$ that contains $\overrightarrow{F}^*$. We say that $F$ is \textit{carried} by $C_F$. Every rational point in $C_F$ is an admissible solution since any coordinate corresponding to a disk type not present in $F$ is zero. If $F$ is a normal surface whose projective solution class is a vertex of $\mathcal{P}_\mathcal{T}$, $F$ is called a \textit{vertex surface}. The finite set of vertex surfaces can be found from the system of matching equations by basic methods in linear algebra and establish a basis for many algorithms of $3$-manifolds. 

A normal surface $F$ is \textit{least weight} if it has least weight among all surfaces in its isotopy class. $F$ is called a \textit{lw-surface}. A face $C$ in the projective solution space $\mathcal{P}_\mathcal{T}$ is \textit{least weight} if every normal surface carried by $C$ is a lw-surface. $C$ is called a \textit{lw-face}. A lw-face $C$ is \textit{complete} if whenever $C$ carries a surface $F$ it also carries all lw-surfaces that are isotopic to $F$. $\mathcal{LW}_\mathcal{T}$ denotes the subcomplex of $\mathcal{P}_\mathcal{T}$ of all lw-faces and is called the \textit{least weight complex}. An important property of $\mathcal{LW}_\mathcal{T}$ is the following.

\begin{theorem}[\cite{ojm/1200786486} Theorem 4.5]
Let M be a compact, orientable, irreducible, $\partial$-irreducible, 3-manifold. There exists a finite collection of complete lw-faces carrying every compact, orientable, incompressible, $\partial$-incompressible, least weight, normal surface in M.
\end{theorem}

\subsection{The Orbit Counting Algorithm}

In this section we introduce the orbit counting algorithm presented in Section 4 of~\cite{agol2004computationalcomplexityknotgenus}. This combinatorial procedure counts the number of orbits in a set of integers under a certain pseudogroup action. It can then be used to count the number of components of a normal surface.    

Let  $[1, N] \subseteq \mathbb{N} \cup \{0 \}$ be an interval of integers. A bijection $g\colon [a, b] \to [c, d]$ defined on subintervals $[a, b], [c, d] \subseteq [1, N]$ which is either increasing or decreasing is called a \textit{pairing}. A pairing is \textit{orientation preserving} if it sends $a$ to $c$ and $b$ to $d$ and is \textit{orientation reversing} if it sends $a$ to $d$ and $b$ to $c$. The \textit{width} of an interval $[a, b]$ is the number of integers it contains and is denoted $|[a, b]| = b - a + 1$. The \textit{width} of a pairing $g\colon [a, b] \to [c, d]$ is the width of its domain and range and is denoted $|g| = b - a + 1 = d - c + 1$. If $g$ is an orientation preserving pairing, its \textit{translation distance} is how far it moves its integers, $c - a = d - b$. The pairing $g$ is said to be \textit{periodic} with \textit{period} $t$ if it is orientation preserving, has translation distance $t$ and if its domain and range overlap, hence $a < c = a +t \le b + 1$. The interval $[a, d]$ is called a \textit{periodic interval} of period $t$.  

Consider an interval $[1, N]$ and a collection of pairings $\{ g_i \}, 1 \le i \le k$ defined on subintervals of $[1, N]$. A subinterval of $[1, N]$ is called \textit{static} if it does not meet with any domains or ranges of pairings in $\{ g_i \}$. $\{ g_i \}$ generates a pseudogroup under composition of pairings when defined, inverses and the restriction of the identity map. We gain a partition of $[1, N]$ where any two integers are in the same \textit{orbit} if there exists a pairing in the pseudogroup generated by $\{ g_i \}$ that sends one to the other. Our goal is to count the number of such orbits. We apply a series of modifications to the interval $[1, N]$ and pairings $\{ g_i \}$ in order to simplify the pseudogroup. 

\begin{description}
\item[Periodic merger]
Let $g_1$, $g_2$ be periodic pairings with periods $t_1$, $t_2$, associated to periodic intervals $R_1$, $R_2$ respectively. Assume $R_1$ and $R_2$ overlap and $|R_1 \cup R_2| \ge t_1 + t_2$. A \textit{periodic merger} replaces $g_1$ and $g_2$ with a periodic pairing $g$ on $R_1 \cup R_2$ with period $\gcd(t_1, t_2)$. 

\item[Contraction]
Let $[r, s]$ be a static interval. A \textit{contraction} removes this interval from $[1, N]$ and adjusts all pairings accordingly. The interval $[1, N]$ is replaced with $[1, N - (s - r + 1)]$ and any point $x$ in the domain or range of a pairing $g_i$ that lies on the right side of $[r, s]$ is replaced with $x - (s - r + 1)$.

\item[Trimming]
\textit{Trimming} modifies an orientation reversing pairing so that its domain and range are disjoint. Let $g\colon [a, b] \to [c, d]$ be an orientation reversing pairing whose domain and range overlap, $g(a) = d, g(b) = c, c \le b$. Define the pairing $g'\colon [a, \frac{a + d}{2}) \to (\frac{a + d}{2}, d]$ and replace $g$ with $g'$. We say that $g'$ is obtained by \textit{trimming} $g$. Note that $g'$ is also an orientation reversing pairing.

\item[Truncation]
Suppose there is a rightmost subinterval $[N' + 1, N]$ of $[1, N]$ that meets the domain or range of only one pairing $g\colon [a, b] \to [c, N]$ so $c \le N' + 1 \le N$. \textit{Truncation} "peels off" this subinterval by shortening the entire interval $[1, N]$ to $[1, N']$ and from the domain and range of $g$. This change does not affect the orbit structure. If $g$ is orientation preserving it is replaced with $g'\colon [a, b - (N - N')] \to [c, N']$. If $g$ is orientation reversing truncation is only performed when its domain and range are disjoint. First trim $g$ if necessary, then replace it with $g'\colon [a + (N - N'), b] \to [c, N']$. Replacing $g$ with $g'$  is called \textit{truncating} $g$.
 
\item[Transmission]
\textit{Transmission} composes two pairings and is used to shift the domain and range of a pairing $g_2  \colon [a_2, b_2] \to [c_2, d_2]$ by another pairing $g_1 \colon [a_1, b_1] \to [c_1, d_1]$ as much as possible to the left. This allows us to apply truncation which is performed on the rightmost side of the interval.

Let $g_1$ be an arbitrary pairing whose range contains the range of $g_2$. If $g_1$ is orientation reversing we assume its domain and range are disjoint since it can be trimmed if necessary. If the domain of $g_2$ is not contained in the range of $g_1$ define $g_2' = {g_1}^{-r} \circ g_2$ where $r=1$ if $g_1$ is orientation reversing and $r \ge 1$ is the largest integer such that ${g_1}^{-r+1}([c_2, d_2]) \subseteq [c_1, d_1]$. Otherwise if the domain of $g_2$ is also contained in the range of $g_1$ define $g_2' = {g_1}^{-r} \circ g_2 \circ {g_1}^{s}$ where $s=1$ if $g_1$ is orientation reversing and $s \ge 1$ is the largest integer such that ${g_1}^{-s+1}([a_2, b_2]) \subseteq [c_1, d_1]$ ($r$ is the same as before). Replacing $g_2$ with $g_2'$ is called \textit{transmitting} $g_2$ by $g_1$.

\end{description}

Observe that all modifications either preserve or shorten the interval and preserve or reduce the total number of pairings. An important trait of these modifications is the following.

\begin{lemma}
A contraction decreases the number of orbits of a pseudogroup by the width of the contracted interval. Periodic mergers, trimmings, truncations and transmissions preserve the number of orbits.   
\end{lemma}

Applying a series of modifications we obtain a sequence of pseudogroups of intervals and pairings that terminates at an empty interval where there is a one to one correspondence between the orbits at each step. 

\begin{algorithm}
\textbf{(Orbit Counting Algorithm)}
Consider a pseudogroup of pairings $\{g_i \colon [a_i, b_i] \to [c_i, d_i]\}$, $1 \le i \le k$ acting on $[1, N]$ and keep a counter which is initially set to $0$. We then apply modifications according to the following algorithm. The entire interval at each step is denoted $[1, N']$.

\begin{enumerate}
\item Remove any trivial pairings that are restrictions of the identity.
\item Make all possible contractions. Increase the orbit counter by the sum of widths of all contracted intervals. If there are no pairings remaining output the number of orbits and terminate. 
\item Trim all relative orientation reversing pairings.
\item Perform all possible periodic mergers.
\item Take all pairings $g_j$ whose range contains $N'$. Of such pairings let $g \colon [a, b] \to [c, N']$ be a pairing whose range contains all other ranges of pairings $g_j$. Transmit all $g_j$ by $g$ if $g \neq g_j$.
\item Take the smallest value $c$ such that $[c, N']$ meets only one pairing. Truncate this pairing.
\end{enumerate}
These steps are repeated until $[1, N'] = \emptyset$ and $k = 0$. Return the final value recorded by the counter. 
\end{algorithm}

The resulting counter is the number of orbits.

\begin{theorem}
\label{oca_terminates}
The orbit counting algorithm finds the number of orbits of the action of the pairings ${\{g_i\}}_{i=1}^k$ on the interval $[1, N]$ in time bounded by a polynomial in $k \log N$.    
\end{theorem}

This orbit counting algorithm can be utilized to count the number of components of a normal surface. Let $M$ be a 3-manifold with a triangulation $\mathcal{T}$ and let $F$ be a normal surface in $M$. Fixing an orientation and order on the edges of $\mathcal{T}$, we can correspond an integer interval $[1, N]$ to the intersection points $F \cap \mathcal{T}^{(1)}$. Then for each 2-face in $\mathcal{T}^{(2)}$, the arcs $F \cap \mathcal{T}^{(1)}$ give rise to pairings on subintervals of $[1, N]$. There is one pairing per arc type. Then the number of components of $F$ corresponds to the number of orbits of this pseudogroup.     

\begin{corollary}
Let $M$ be a 3-manifold with a triangulation $\mathcal{T}$ with $t$ tetrahedra and let $F$ be a normal surface in $M$ with weight $w$. There is an algorithm that counts the number of components of $F$ in time bounded by a polynomial in $t \log w$.
\end{corollary}

\section{Pseudogroups in Continuous Setting\label{contipg}}
For a normal surface $F$ its corresponding pseudogroup is defined on a discrete set. Now consider the general normal sum of normal surfaces $F$ and $G$, $xF + yG$ where $x$ and $y$ represent the number of copies of $F$ and $G$ respectively. Instead of finding the pseudogroup of $xF + yG$ for every combination of $x, y$, we would like to construct and perform calculations on a pseudogroup written in terms of $x$ and $y$. That way we may obtain results for any normal surface $xF + yG$ just by plugging in numbers for $x, y$. Since the orbit counting algorithm in~\cite{agol2004computationalcomplexityknotgenus} is performed on a discrete set, we generalize this procedure by adapting pseudogroups of discrete integer intervals to continuous intervals of polynomials.

\subsection{The Simplification Algorithm of Continuous Pseudogroups}

We consider a \textit{polynomial interval} $[p(x_1, ..., x_n), q(x_1, ..., x_n)]$ where $p(x_1, ..., x_n) = a_1x_1 + ... + a_nx_n$, $q(x_1, ..., x_n) = b_1x_1 + ... + b_nx_n$ are linear homogeneous polynomials on $n$ indeterminates $x_1, ..., x_n$ with coefficients in $\mathbb{R}$. Henceforth we denote $\textbf{x} = (x_1, ..., x_n)$ for simplicity. The \textit{width} of a polynomial interval $[p(\textbf{x}), q(\textbf{x})]$ is defined as the difference between the endpoints and denoted $|[p(\textbf{x}), q(\textbf{x})]| = q(\textbf{x}) - p(\textbf{x})$. We define a \textit{polynomial pairing} as $g \colon [a(\textbf{x}), b(\textbf{x})] \to [c(\textbf{x}), d(\textbf{x})]$ such that $a, b, c, d$ are linear homogeneous polynomials on $\textbf{x}$, $b(\textbf{x}) - a(\textbf{x}) = d(\textbf{x}) - c(\textbf{x})$ and either $g(a) = c$, $g(b) = d$ or $g(a) = d$, $g(b) = c$. A polynomial pairing where $g(a) = c$, $g(b) = d$ is called \textit{orientation preserving} while a polynomial pairing where $g(a) = d$, $g(b) = c$ is called \textit{orientation reversing}. The \textit{width} of a polynomial pairing $g$ is the width of its domain and range and denoted $|g| = b(\textbf{x}) - a(\textbf{x}) = d(\textbf{x}) - c(\textbf{x})$. The \textit{inverse} of a polynomial pairing $g$ switches the domain and range, $g^{-1} \colon [c(\textbf{x}), d(\textbf{x})] \to [a(\textbf{x}), b(\textbf{x})]$. Given $t_1, ..., t_n \in \mathbb{N} \cup \{0 \}$, polynomials can naturally be evaluated to obtain numerical intervals by setting $x_1 = t_1, ..., x_n = t_n$. We denote this evaluation of polynomials $E_{\textbf{t}}(p(\textbf{x})) = p(\textbf{t})$ where $\textbf{t} = (t_1, ..., t_n)$.

We now describe a correspondence between polynomial intervals and polynomial pairings to integer intervals and integer pairings. Let $t_1, ..., t_n \in \mathbb{N} \cup \{0 \}$. We define a map $T_{\textbf{t}}$ from the set of all polynomial intervals to the set of all integer intervals as follows: for a polynomial interval $[p(\textbf{x}), q(\textbf{x})]$ define $T_{\textbf{t}}([p(\textbf{x}), q(\textbf{x})]) = [p(\textbf{t}) + \frac{1}{2}, q(\textbf{t}) + \frac{1}{2}] \cap \mathbb{Z}$. Note that any polynomial pairing $[0, p(\textbf{x})]$ that starts at $0$ is mapped to $[1, p(\textbf{t})]$. $T_{\textbf{t}}$ induces a map $T_{\textbf{t}}^*$ on polynomial pairings to integer pairings so that $T_{\textbf{t}}^* (g \colon [a(\textbf{x}), b(\textbf{x})] \to [c(\textbf{x}), d(\textbf{x})]) = g^* \colon [a(\textbf{t}) + \frac{1}{2}, b(\textbf{t}) + \frac{1}{2}] \cap \mathbb{Z} \to [c(\textbf{t}) + \frac{1}{2}, d(\textbf{t}) + \frac{1}{2}] \cap \mathbb{Z}$.

The correspondence $T_{\textbf{t}}$ preserves the width of intervals when evaluated.

\begin{remark}
\label{width_preserved}
Let $t_1, ..., t_n \in \mathbb{N} \cup \{0 \}$ and $[p(\textbf{x}), q(\textbf{x})]$ be a polynomial interval. Then $E_{\textbf{t}}(|[p(\textbf{x}), q(\textbf{x})]|) = |(T_{\textbf{t}}([p(\textbf{x}), q(\textbf{x})])|$. The same holds for $T_{\textbf{t}}^*$.
\end{remark}

Now consider the polynomial interval $[0, N(\textbf{x})]$ and a collection of polynomial pairings $\{ g_i \colon [a_i(\textbf{x}), b_i(\textbf{x})] \to [c_i(\textbf{x}), d_i(\textbf{x})] \}$. We assume that all endpoints $q(\textbf{x})$ of all domains and ranges of $\{ g_i\}$ satisfy the condition that $0 \le E_{\textbf{t}}(q(\textbf{x})) \le E_{\textbf{t}}(N(\textbf{x}))$ for any choice of $t_1, ..., t_n \in \mathbb{N} \cup \{0 \}$. Then applying $T_{\textbf{t}}$ we obtain an integer interval $T_{\textbf{t}}([0, N(\textbf{x})])$ and collection of integer pairings $\{ T_{\textbf{t}}^*(g_i) \}$ which generates a pseudogroup. We call such a collection of polynomial pairings that gives rise to a pseudogroup of integer pairings for all $t_1, ..., t_n \in \mathbb{N} \cup \{0 \}$ a \textit{continuous pseudogroup}. To make the distinction we will call pseudogroups of integer pairings as \textit{discrete pseudogroups} henceforth.

Our goal is to perform modifications to simplify a continuous pseudogroup so that they correspond to modifications of discrete pseudogroups as in~\cite{agol2004computationalcomplexityknotgenus}. We first define the notion of comparison between polynomials. A polynomial $p(\textbf{x})$ is defined to be \textit{smaller than} $q(\textbf{x})$ if all coefficients of $q(\textbf{x}) - p(\textbf{x})$ are nonnegative. $p(\textbf{x})$ is smaller than $q(\textbf{x})$ if and only if $E_{\textbf{t}}(p(\textbf{x})) \le E_{\textbf{t}}(q(\textbf{x}))$ for all possible $t_1, ..., t_n \in \mathbb{N} \cup \{0 \}$. $q(\textbf{x})$ is said to be \textit{greater than} $p(\textbf{x})$. If there exist distinct sets $\{ t_1, ..., t_n \} \subset \mathbb{N} \cup \{0 \}$ and $\{ s_1, ..., s_n \} \subset \mathbb{N} \cup \{0 \}$ such that $E_{\textbf{t}}(p(\textbf{x})) < E_{\textbf{t}}(q(\textbf{x}))$ and $E_{\textbf{s}}(p(\textbf{x})) > E_{\textbf{s}}(q(\textbf{x}))$ we say that $p(\textbf{x})$ and $q(\textbf{x})$ are \textit{uncomparable}. Otherwise $p(\textbf{x})$ and $q(\textbf{x})$ are \textit{comparable}. If $o, p, q, r$ are all comparable polynomials and $o \le p \le q \le r$ then the interval $[p, q]$ is said to be contained in $[o, r]$. Polynomials $p, q$ are said to be contained in $[o, r]$. We can define the composition of polynomial pairings when the range of one pairing is contained in the domain of the other. Let $g \colon [a, b] \to [p, q]$, $h \colon [o, r] \to [c, d]$ and assume $[p, q]$ is contained in $[o, r]$. If $h$ is orientation preserving the composition of $h$ and $g$ is defined $h \circ g \colon [a, b] \to [p + (c - o), q + (c - o)]$. If $h$ is orientation reversing the composition of $h$ and $g$ is defined $h \circ g \colon [a, b] \to [-p + (d - o), -q + (d - o)]$. Note that the composition of two orientation preserving pairings and two orientation reversing results in an orientation preserving pairing whereas the composition of an orientation preserving pairing and orientation reversing pairing results in an orientation reversing pairing.

A modification on a continuous pseudogroup can only be performed if the involved polynomials are all comparable. Consider the interval $[0, N(\textbf{x})]$ and a collection of polynomial pairings $\{ g_i \colon [a_i(\textbf{x}), b_i(\textbf{x})] \to [c_i(\textbf{x}), d_i(\textbf{x})] \}$. All endpoints stated below are polynomials.

\begin{description}
\item[Contraction]
Suppose $r, s$ are comparable to all endpoints of domains and ranges of $\{ g_i\}$ and assume $[r, s]$ is a static interval. A \textit{contraction} removes this interval from $[0, N]$ and replaces it with $[0, N - (s - r)]$. Any domain or range of a pairing that lies on the right side of $[r, s]$ has its endpoints shifted by $- (s - r)$.

\item[Trimming]
Let $g\colon [a, b] \to [c, d]$ be an orientation reversing pairing where $a, b, c, d$ are comparable and $c \le b$. If $\frac{a + d}{2}$ is a polynomial with coefficients in $\mathbb{Z}$ we can perform a \textit{trimming} on $g$ that replaces it with $g'\colon [a, \frac{a + d}{2}) \to (\frac{a + d}{2}, d]$.

\item[Truncation]
Suppose there is a rightmost subinterval $[N', N]$ of $[0, N]$ so that $N'$ is comparable with all endpoints of domains and ranges of $\{ g_i\}$ and $[N', N]$ lies in the domain and range of only one pairing $g\colon [a, b] \to [c, N]$, $c \le N' \le N$. \textit{Truncation} replaces $[0, N]$ with $[0, N']$. If $g$ is orientation preserving it is replaced with $g'\colon [a, b - (N - N')] \to [c, N']$. If $g$ is orientation reversing truncation is only performed when its domain and range are disjoint. First trim $g$ if necessary, then replace it with $g'\colon [a + (N - N'), b] \to [c, N']$. Replacing $g$ with $g'$  is called \textit{truncating} $g$.
 
\item[Transmission]
Suppose the endpoints of the domains and ranges of $g_1$ and $g_2$ are all comparable. Now let $g_1$ be a pairing whose range contains the range of $g_2$. If $g_1$ is orientation reversing we assume its domain and range are disjoint since it can be trimmed if necessary. If the domain of $g_2$ is not contained in the range of $g_1$ define $g_2' = {g_1}^{-1} \circ g_2$. Otherwise if the domain of $g_2$ is also contained in the range of $g_1$ define $g_2' = {g_1}^{-1} \circ g_2 \circ {g_1}^{1}$. Replacing $g_2$ with $g_2'$ is called \textit{transmitting} $g_2$ by $g_1$.
\end{description}

Note that all steps that require calculating the gcd are not adapted for continuous pseudogroups. Moreover, trimming is only allowed when the resulting pairing has polynomials with integer coefficients as its endpoints. With these modifications we can construct an algorithm that simplifies continuous pseudgroups similarly to the orbit counting algorithm for discrete pseudogroups. We keep a counter that is initially set to $0$. The entire interval at each step is denoted $[0, N'(\textbf{x})]$.

\begin{algorithm}
\label{simplification_conti_pg}
\textbf{(Simplification Algorithm for Continuous Pseudogroups)}
Consider a continuous pseudogroup of polynomial pairings $\{ g_i \colon [a_i(\textbf{x}), b_i(\textbf{x})] \to [c_i(\textbf{x}), d_i(\textbf{x})] \}$ acting on
$[0, N(\textbf{x})]$. We keep a counter that is initially set to $0$. The entire interval at each step is denoted $[0, N'(\textbf{x})]$

\begin{enumerate}
\item Remove any trivial polynomial pairings with width $0$. Remove polynomial pairings that have the same domain and range and are orientation preserving.
\item Take all endpoints of domains and ranges of polynomial pairings to check if they are comparable. If there are any polynomials that are uncomparable, terminate and output the counter and current continuous pseudogroup. This step is performed after each step 3-6.
\item Make all possible contractions. Increase the counter by the sum of widths of all contracted intervals. If there are no polynomial pairings remaining output the counter and terminate.
\item Trim all relative orientation reversing polynomial pairings.
\item Take all polynomial pairings $g_j$ whose range contains $N'$. Of such polynomial pairings let $g \colon [a, b] \to [c, N']$ be one whose range contains all other ranges of polynomial pairings $g_j$. Transmit all $g_j$ by $g$ if $g \neq g_j$.
\item Take the smallest value $c$ such that $[c, N']$ meets only one polynomial pairing. Truncate this polynomial pairing.
\end{enumerate}
These steps are repeated until either we encounter polynomials that are uncomparable or when $[0, N'] = [0, 0]$ and $\{ g_i \} = \emptyset$. If any uncomparable polynomials are found return the current pseudogroup. If we reach $[0, N'] = [0, 0]$ and $\{ g_i \} = \emptyset$ return the final polynomial recorded by the counter.
\end{algorithm}

In the latter case, due to Remark~\ref{width_preserved} the final polynomial $C(\textbf{x})$ obtained from the counter derives the number of orbits of the continuous pseudogroup. This means that any discrete pseudogroup obtained from $T_{\textbf{t}}$ has $E_{\textbf{t}}(C(\textbf{x}))$ orbits. Also observe that each step of Algorithm~\ref{simplification_conti_pg} on $\{ g_i \}$ can be evaluated with $\textbf{t}$ to obtain a series of discrete pseudogroups and modifications on $\{ T_{\textbf{t}}^*(g_i) \}$. This is a subsequence of the orbit counting algorithm of $\{ T_{\textbf{t}}^*(g_i) \}$. 

\subsection{Linear Transformations of Continuous Pseudogroups}

In this section we define the concept of linear transformations of continuous pseudogroups. Let $\mathbb{X}^n$, $\mathbb{Y}^n$ be vector spaces over $\mathbb{R}$ spanned by the indeterminates $\{ x_1, ..., x_n \}$, $\{ y_1, ..., y_n \}$ respectively. Let $g \colon [a(\textbf{x}), b(\textbf{x})] \to [c(\textbf{x}), d(\textbf{x})] \}$ be a continuous pairing and $L \colon \mathbb{X}^n \to \mathbb{Y}^n$ a linear transformation whose transformation matrix has positive entries. We define a \textit{linear transformation on continuous pairings} $L^*$ induced from $L$ by applying $L$ on each of the endpoints of the domains and ranges of a pairing $g \colon [a(\textbf{x}), b(\textbf{x})] \to [c(\textbf{x}), d(\textbf{x})]$, $L^*(g) = h \colon [L(a(\textbf{x})), L(b(\textbf{x}))] \to [L(c(\textbf{x})), L(d(\textbf{x}))]$. Note that $h$ is also a continuous pairing. Given a continuous pseudogroup $\{ g_i \}$ we may apply $L^*$ to each pairing to obtain $\{ L^*(g_i)\}$.  We call this a \textit{linear transformation on a continuous pseudogroup}. Note that the orbit structure of a continuous pseudogroup is preserved by linear transformation.

\begin{remark}
Let $\{ g_i\}$ be a continuous pseudogroup, $L^*$ a linear transformation on continuous pairings and $t_1, ..., t_n \in \mathbb{N} \cup \{0 \}$. $E_{\textbf{t}}$ is the evaluation map of $\textbf{t}$. Then the number of orbits of $\{ E_{\textbf{t}}(g_i)\}$ and $\{ E_{\textbf{t}}(L^*(g_i))\}$ are equal.
\end{remark}

Consider a continuous pseudogroup $\{ g_i \colon [a_i(\textbf{x}), b_i(\textbf{x})] \to [c_i(\textbf{x}), d_i(\textbf{x})] \}$ and two distinct sets of integers $t_1, ..., t_n \in \mathbb{N} \cup \{0 \}$ and $t'_1, ..., t'_n \in \mathbb{N} \cup \{0 \}$. Observe that the series of modifications in the orbit counting algorithm of $\{ T_{\textbf{t}}^*(g_i) \}$ and $\{ T_{\textbf{t'}}^*(g_i) \}$ may differ despite the fact that they are discrete pseudogroups obtained from evaluating the same continuous pseudogroup. This implies that the steps of Algorithm~\ref{simplification_conti_pg} on $\{ g_i \}$ may differ depending on the subspace of $\mathbb{X}^n$. Linear transformations are used in order to analyze continuous pseudogroups on such subspaces of $\mathbb{X}^n$. 

We elaborate with the following example: let $\{ g \colon [0, 2x_1] \to [2x_2, 2x_1 + 2x_2]\}$ be a continuous pseudogroup on $[0, 2x_1 + 2x_2]$ consisting of one continuous orientation reversing pairing. Notice the polynomials $x_1$ and $x_2$ are uncomparable and the Algorithm~\ref{simplification_conti_pg} terminates immediately. Using linear transformation we will see that the number of orbits is $2x_2$ when $x_1 \le x_2$ and $x_1 + x_2$ when $x_1 \ge x_2$. Let $t_1 =2, t_2=3$ and $t'_1=3, t'_2=2$. $\{ T_{t_1,t_2}^*(g) \}$ is the discrete pseudogroup $\{ g_t \colon [1, 4] \to [7, 10] \}$ on $[1, 10]$ and $\{ T_{t'_1,t'_2}^*(g) \}$ is the discrete pseudogroup $\{ g_{t'} : [1, 6] \to [5, 10] \}$ on $[1, 10]$ where both $g_t, g_{t'}$ are orientation reversing. The orbit counting algorithm of $\{ T_{t_1,t_2}^*(g) \}$ consists of two steps: 

\begin{enumerate}
    \item Contract the static interval $[5, 6]$ to get the pseudogroup $\{[1, 4] \to [5, 8]\}$ on $[1, 8]$
    \item Truncate the pairing $[1, 4] \to [5, 8]$ to get the pseudogroup $\{\}$ on $\emptyset$.
\end{enumerate}

The count of orbits is $2+4=6$. The orbit counting algorithm of $\{ T_{t'_1,t'_2}^*(g) \}$ differs: 

\begin{enumerate}
    \item Trim $g_{t'}$ to get the pseudogroup $\{[1, 5.5) \to (5.5, 10] = [1, 5] \to [6, 10]\}$ on $[1, 10]$
    \item Truncate the pairing $[1, 5] \to [6, 10]$ to get $\{\}$ on $\emptyset$.
\end{enumerate}

The count of orbits is $5$. 

We now consider $\{ g\colon [0, 2x_1] \to [2x_2, 2x_1 + 2x_2]\}$ on the subsets $\{ (x_1, x_2)|x_1 \le x_2 \}$ and $\{ (x_1, x_2)|x_1 \ge x_2 \}$ of $\mathbb{X}^2$. The assumption $x_1 \le x_2$ corresponds to applying a linear transformation $L: \mathbb{X}^2 \to \mathbb{Y}^2$ where $L(x_1) = y_1$, $L(x_2) = y_1 + y_2$. We obtain the continuous pseudogroup $\{L^*(g)\colon [0, 2y_1] \to [2y_1 + 2y_2, 4y_1 + 2y_2] \}$ on $[0, 4y_1 + 2y_2]$. Note that polynomials $2y_1, 2y_1 + 2y_2, 4y_1 + 2y_2$ are all comparable. The simplification algorithm for $\{L^*(g) \}$ is as follows:

\begin{enumerate}
    \item Contract the static interval $[2y_1, 2y_1 + 2y_2]$ to get the pseudogroup $\{[0, 2y_1] \to [2y_1 , 4y_1] \}$ on $[0, 4y_1]$
    \item Truncate the pairing $[0, 2y_1] \to [2y_1 , 4y_1]$ to get the pseudogroup $\{\}$ on $\emptyset$.
\end{enumerate}

The count of orbits is $2y_2 + 2y_1$ or equivalently $L^{-1}(2y_2 + 2y_1) = 2x_2$. The orbit count and steps above correspond to the orbit counting algorithm of discrete pseudogroup $\{ T_{t_1,t_2}^*(g) \}$. 

The assumption $x_1 \ge x_2$ corresponds to applying a linear transformation $L'\colon \mathbb{X}^2 \to \mathbb{Y}^2$ where $L'(x_1) = y_1 +y_2$, $L'(x_2) = y_2$. We obtain the continuous pseudogroup $\{L'^*(g): [0, 2y_1 + 2y_2] \to [2y_2, 2y_1 + 4y_2]$ on $[0, 2y_1 + 4y_2]$. The polynomials $2y_1 + 2y_2, 2y_2, 2y_1 + 4y_2$ are all comparable. The simplification algorithm for $\{L'^*(g) \}$ is:

\begin{enumerate}
    \item Trim $L'^*(g)$ to get the pseudogroup $\{[0, y_1 + 2y_2] \to [y_1 + 2y_2 , 2y_1 + 4y_2] \}$ on $[0, 2y_1 + 4y_2]$
    \item Truncate the pairing $[0, y_1 + 2y_2] \to [y_1 + 2y_2 , 2y_1 + 4y_2]$ to get the pseudogroup $\{\}$ on $\emptyset$.
\end{enumerate}

The count of orbits is $y_1 + 2y_2$ or equivalently $L'^{-1}(y_1 + 2y_2) = x_1 + x_2$. This corresponds to the discrete pseudogroup $\{ T_{t'_1,t'_2}^*(g) \}$. The orbit count and steps above correspond to the orbit counting algorithm of the discrete pseudogroup $\{ T_{t'_1,t'_2}^*(g) \}$.

\section{The Algorithm\label{algorithm}}
We now describe an algorithm that attempts to find the count of connected surfaces in a $3$-manifold. Let $M$ be a $3$-manifold with a triangulation $\mathcal{T}$. Since an arbitrary normal surface of $M$ can be written as a general normal sum of the fundamental surfaces, we first aim to find the number of components of a normal surface that is not fundamental.

\begin{algorithm}
\label{pseudogroups_sums_of_surfaces}
Given a set of compatible normal surfaces $\{S_1, ..., S_n \}$ in $M$, we can construct their general normal sum $x_1S_1 + ...+x_nS_n$ where $x_i$ represents the number of copies of $S_i$. A continuous pseudogroup $G_{\{S_1, ..., S_n \}}$ whose number of orbits equals the number of components of $x_1S_1 + ...+x_nS_n$ is constructed by the following steps:

\begin{enumerate}
    \item Fix an order on the edges $\{ e_1, ...e_{|\mathcal{T}^{(1)}|} \}$ of $\mathcal{T}^{(1)}$ and an orientation for each edge.
    \item For each edge $e_I$ $(1 \le I \le |\mathcal{T}^{(1)}|)$, find the number of intersections $x_1S_1 + ...+x_nS_n \cap e_I$ as a polynomial $p_I(\textbf{x})$ where each coefficient of $x_j$ is the number of intersections of $S_j$ and $e_I$.
    \item Correspond each edge $e_I$ to a polynomial interval $P_I = [\sum\limits_{i=0}^{I-1} p_i(\textbf{x}), \sum\limits_{i=0}^{I} p_i(\textbf{x})]$ where $p_0(\textbf{x}) = 0$.
    \item Let $t$ be a face in $\mathcal{T}^{(2)}$ and let $e_I, e_J$ be the edges of $t$ defining a given arc type. Find the number of intersections $x_1S_1 + ...+x_nS_n \cap t$ of the given arc type as a polynomial $w(\textbf{x})$ where each coefficient of $x_j$ is the number of intersections of $S_j$ and $t$. Construct a polynomial pairing $g_{t_{I, J}}$ of width $w(\textbf{x})$ whose domain and range are contained in polynomial intervals $P_I, P_J$. The orientation on $e_I, e_J$ determine whether the domain and range are adjacent to the start or end points of $P_I, P_J$ and whether the pairing is orientation preserving or reversing. For each arc type of each face of $\mathcal{T}^{(2)}$ construct a polynomial pairing in this way.
    \item Output a continuous pseudogroup of polynomial pairings $G_{\{S_1, ..., S_n \}} = \{ g_{t_{I, J}}\}$ acting on $[0, \sum\limits_{i=1}^{|\mathcal{T}^{(1)}|} p_i(\textbf{x})]$ 
\end{enumerate}
\end{algorithm}

By construction all polynomials involved in $G_{\{S_1, ..., S_n \}}$ are comparable and contained in $[0, \sum\limits_{i=1}^{|\mathcal{T}^{(1)}|} p_i(\textbf{x})]$. 

We utilize this algorithm for a $3$-manifold $M$ to find a description for all connected normal surfaces. We follow the procedure summarized in Section 6.12 of~\cite{Dunfield_2022} to compute the least weight complex $\mathcal{LW_T}$ and enumerate all isotopy classes of normal surfaces in $\mathcal{LW_T}$ accordingly. Ideally we could apply Algorithm~\ref{pseudogroups_sums_of_surfaces} to all enumerated normal surfaces, but since our ultimate goal is to identify patterns for the count of connected surfaces we restrict our attention to $\mathcal{LW_T}$ that satisfy certain conditions. We first ensure that all isotopy classes in $\mathcal{LW_T}$ consist of a single normal surface as described in~\cite{Dunfield_2022}. We also check that the vertex surfaces of $\mathcal{LW_T}$ constitute the collection of fundamental surfaces from which all normal surfaces can be constructed from.

\begin{algorithm}
\label{main_algorithm}
Take a $3$-manifold $M$ with a triangulation $\mathcal{T}$. The following algorithm provides a description for the count of connected surfaces under certain conditions. 
\begin{enumerate}
    \item Find a LW-complex $\mathcal{LW_T}$ for $M$.
    \item For each complete $lw$-face $C$ in $\mathcal{LW_T}$ check that every normal surface carried by $C$ can be written as a normal sum of its vertex surfaces. If not, the algorithm cannot be applied and terminates.
    \item For each complete essential $lw$-face $C$ in $\mathcal{LW_T}$ apply Algorithm~\ref{pseudogroups_sums_of_surfaces} to obtain a continuous pseudogroup $G_C$.
    \item Apply Algorithm~\ref{simplification_conti_pg} to each continuous pseudogroup $G_C$. Output the set of results $\{R_{C_1},  ..., R_{C_n} \}$ for each $G_C$. $R_{C_i}$ is either a polynomial or a pseudogroup.
\end{enumerate}
\end{algorithm}

In practice step 2 amounts to checking that the normal coordinates of the vertex surfaces of $C$ form a Hilbert basis for the convex cone over $C$. For a strictly convex cone $\mathcal{C} \subset \mathbb{Z}^d$, the Hilbert basis of $\mathcal{C}$ is the set of all irreducible elements in the semigroup $\mathcal{C} \cap \mathbb{Z}^d$. 

For $3$-manifolds with $\mathcal{LW_T}$ whose $lw$-faces all have dimension $1$ the algorithm attempts to simplify the corresponding continuous pseudogroups further with linear transformations. 

\begin{algorithm}
\label{simplify_further}
Let $\{R_{C_1}, ..., R_{C_n} \}$ be a set of results obtained from applying Algorithm~\ref{main_algorithm} on a $3$-manifold $M$. The following procedure further simplifies those results under certain conditions. 

\begin{enumerate}
    \item Check that every complete essential $lw$-face $C$ in $\mathcal{LW_T}$ is $1$-dimensional with $2$ vertex surfaces. If not, the algorithm cannot be applied and terminates.
    \item If every $R_{C_i}$ is a polynomial the algorithm terminates immediately.
    \item If $R_{C_i}$ is a pseudogroup then all polynomials involved are written in terms of two indeterminates $x_1, x_2$. Take the vector space $\mathbb{X}^2$ and consider its $8$ subsets divided by equations $x_1 = 0$, $x_2 = 3x_1$, $x_2 = 2x_1$, $x_2 = \frac{3}{2}x_1$, $x_2 = x_1$, $x_2 = \frac{2}{3}x_1$, $x_2 = \frac{1}{2}x_1$, $x_2 = \frac{1}{3}x_1$, $x_2 = 0$. For each subset, we apply the corresponding linear transformation to obtain $8$ pseudogroups.
    \item Apply Algorithm~\ref{simplification_conti_pg} for all $8$ pseudogroups.
    \item Output the $8$ resulting pseudogroups or polynomials. If the result is a polynomial, apply the corresponding inverse linear transformation beforehand.  
\end{enumerate}
\end{algorithm}

Theoretically the same logic in Algorithm~\ref{simplify_further} can be applied to $\mathcal{LW_T}$ with faces of dimension higher than $1$. However, we found that even with linear transformations the resulting pseudogroups corresponding to faces of higher dimension consisted of too many continuous pairings and were too complicated to analyze. This is due to the fact that polynomials are more likely to be uncomparable the more indeterminates they are defined on. Hence we only focused on the $1$-dimensional case for efficiency.

\section{Applications: Count of Connected Surfaces of Manifold $o9_{41176}$}
\label{section_app}

All data and code that accompany this paper can be found in an associated Harvard Dataverse dataset at~\cite{DVN/O3QTIQ_2026}. 

Our algorithm was performed on a variety of manifolds in an attempt to find the count of connected surfaces. All computations were performed in SageMath~\cite{sagemath} on KEELING, the School of Earth, Society and Environment computer cluster at the University of Illinois Urbana-Champaign. It was mainly run on the 4330 very large manifolds presented in Section 7 of ~\cite{Dunfield_2022}. In particular, we focused on the manifolds whose count of connected surfaces were conjectured to be irregular in Section 8.6 of~\cite{Dunfield_2022}. 

\begin{figure}[h]
\begin{center}
\begin{tikzoverlay}[width=100mm]{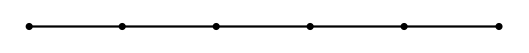}
\tikzstyle{every node}=[font=\large]
    \node[above] at (6,-2) {$N_8$};
    \node[above] at (24,-2) {$N_{10}$};
    \node[above] at (42,-2) {$N_{15}$};
    \node[above] at (60,-2) {$N_{13}$};
    \node[above] at (78,-2) {$N_{11}$};
    \node[above] at (95,-2) {$N_0$};
\tikzstyle{every node}=[font=\normalsize]
    \node[above] at (15,5) {$F_0$};
    \node[above] at (32,5) {$F_1$};
    \node[above] at (50,5) {$F_2$};
    \node[above] at (67,5) {$F_3$};
    \node[above] at (85,5) {$F_4$};
\end{tikzoverlay}
\end{center}
\caption{The $\mathcal{LW_T}$ of $o9_{41176}$}
\label{lw_complex}
\end{figure}

From our calculations we were able to find the count of connected surfaces of the 3-manifold $o9_{41176}$. We used the triangulation data provided by \textit{snappy.OrientableCuspedCensus} in SnapPy~\cite{SnapPy}: 
\\
\hspace*{1cm} $\mathcal{T} = jLvLPQQaehgighgiinxokpnkkhe \_ BaaB$
\\
Note that this is a different triangulation from the default one that was used in~\cite{Dunfield_2022}. The $\mathcal{LW_T}$ of $o9_{41176}$ is a 1-dimensional complex depicted in Figure~\ref{lw_complex} with vertex surfaces $N_0, N_8, N_{10}, N_{11}, N_{13}, N_{15}$ where $N_{15}$ has genus 3 and all the other vertex surfaces have genus 2. We denote each lw-face with vertices $N_8$ and $N_{10}$ as $F_0$, $N_{10}$ and $N_{15}$ as $F_1$, $N_{15}$ and $N_{13}$ as $F_2$, $N_{13}$ and $N_{11}$ as $F_3$, $N_{11}$ and $N_{0}$ as $F_4$. 

\begin{table}[h]
\begin{adjustbox}{center}
\begin{tabular}{p{2cm}|p{4cm}p{4cm}p{4cm}p{4cm}}
\hline
& $F_1 (N_{10}, N_{15})$ & $F_2 (N_{13}, N_{15})$ & $F_3 (N_{11}, N_{13})$ & $F_4 (N_{0}, N_{11})$ \\
\hline
Polynomial interval & $\emptyset$ & $\emptyset$ & $\emptyset$ & $\emptyset$\\
\hline
Polynomial pairings & $\emptyset$ & $\emptyset$ & $\emptyset$ & $\emptyset$ \\
\hline
Polynomial from counter & $x_1$ & $x_0+x_1$ & $x_0+x_1$ & $x_0+x_1$\\
\hline
\noalign{\smallskip}
\end{tabular}
\end{adjustbox}

\begin{adjustbox}{center}
\begin{tabular}{p{2cm}|p{8.5cm}p{8.5cm}}
\hline
& $F_0 (N_8, N_{10})$ & \\
\hline
Polynomial interval & $[0, 20x_0 + 22x_1]$ & \\
\hline
Polynomial pairings
& \begin{tabular}{l}
$[4x_0 + 10x_1, 6x_0 + 10x_1] \tilde\to [18x_0 + 22x_1, 20x_0 + 22x_1]$ \\
$[6x_0 + 12x_1, 8x_0 + 12x_1] \tilde\to [18x_0 + 22x_1, 20x_0 + 22x_1]$ \\
$[8x_0 + 14x_1, 10x_0 + 14x_1] \to [18x_0 + 22x_1, 20x_0 + 22x_1]$ \\
$[12x_0 + 20x_1, 14x_0 + 20x_1] \tilde\to [18x_0 + 22x_1, 20x_0 + 22x_1]$ \\
$[14x_0 + 20x_1, 16x_0 + 20x_1] \to [18x_0 + 22x_1, 20x_0 + 22x_1]$ \\
$[14x_0 + 20x_1, 16x_0 + 20x_1] \to [18x_0 + 22x_1, 20x_0 + 22x_1]$ \\
$[16x_0 + 22x_1, 18x_0 + 22x_1] \tilde\to [18x_0 + 22x_1, 20x_0 + 22x_1]$ \\
$[10x_0 + 18x_1, 14x_0 + 20x_1] \to [14x_0 + 20x_1, 18x_0 + 22x_1]$ \\
$[14x_0 + 20x_1, 17x_0 + 21x_1] \tilde\to [15x_0 + 21x_1, 18x_0 + 22x_1]$ \\
$[4x_0 + 8x_1, 6x_0 + 10x_1] \to [16x_0 + 20x_1, 18x_0 + 22x_1]$ \\
$[4x_0 + 8x_1, 6x_0 + 10x_1] \to [16x_0 + 20x_1, 18x_0 + 22x_1]$ \\
$[3x_0 + 7x_1, 4x_0 + 8x_1] \to [17x_0 + 21x_1, 18x_0 + 22x_1]$ \\
$[7x_0 + 13x_1, 8x_0 + 14x_1] \to [17x_0 + 21x_1, 18x_0 + 22x_1]$ \\
$[8x_0 + 14x_1, 10x_0 + 16x_1] \to [14x_0 + 20x_1, 16x_0 + 22x_1]$ \\
$[11x_0 + 19x_1, 14x_0 + 20x_1] \tilde\to [14x_0 + 20x_1, 17x_0 + 21x_1]$ \\
$[6x_0 + 12x_1, 7x_0 + 13x_1] \to [14x_0 + 20x_1, 15x_0 + 21x_1]$ \\
$[4x_0 + 8x_1, 6x_0 + 10x_1] \to [12x_0 + 18x_1, 14x_0 + 20x_1]$ \\
$[0, 2x_0 + 4x_1] \tilde\to [10x_0 + 16x_1, 12x_0 + 20x_1]$ \\
$[6x_0 + 12x_1, 8x_0 + 14x_1] \tilde\to [10x_0 + 16x_1, 12x_0 + 18x_1]$ \\
$[2x_0 + 4x_1, 3x_0 + 7x_1] \to [10x_0 + 16x_1, 11x_0 + 19x_1]$ \\
$[6x_0 + 10x_1, 6x_0 + 12x_1] \tilde\to [10x_0 + 16x_1, 10x_0 + 18x_1]$ \\
\end{tabular}
& \begin{tabular}{l}
$[2x_0 + 4x_1, 4x_0 + 6x_1] \tilde\to [8x_0 + 14x_1, 10x_0 + 16x_1]$ \\
$[6x_0 + 10x_1, 6x_0 + 12x_1] \to [10x_0 + 14x_1, 10x_0 + 16x_1]$ \\
$[4x_0 + 8x_1, 5x_0 + 9x_1] \tilde\to [9x_0 + 15x_1, 10x_0 + 16x_1]$ \\
$[6x_0 + 12x_1, 7x_0 + 13x_1] \to [8x_0 + 14x_1, 9x_0 + 15x_1]$ \\
$[2x_1, 2x_0 + 4x_1] \to [6x_0 + 12x_1, 8x_0 + 14x_1]$ \\
$[2x_0 + 6x_1, 4x_0 + 8x_1] \to [6x_0 + 12x_1, 8x_0 + 14x_1]$ \\
$[6x_0 + 10x_1, 6x_0 + 12x_1] \to [8x_0 + 12x_1, 8x_0 + 14x_1]$ \\
$[5x_0 + 9x_1, 6x_0 + 10x_1] \to [7x_0 + 13x_1, 8x_0 + 14x_1]$ \\
$[0, 2x_1] \tilde\to [6x_0 + 10x_1, 6x_0 + 12x_1]$ \\
$[2x_0 + 4x_1, 2x_0 + 6x_1] \tilde\to [6x_0 + 10x_1, 6x_0 + 12x_1]$ \\
$[4x_0 + 6x_1, 4x_0 + 8x_1] \to [6x_0 + 10x_1, 6x_0 + 12x_1]$ \\
$[4x_0 + 8x_1, 4x_0 + 10x_1] \to [6x_0 + 10x_1, 6x_0 + 12x_1]$ \\
$[x_0 + 3x_1, 2x_0 + 4x_1] \to [5x_0 + 9x_1, 6x_0 + 10x_1]$ \\
$[3x_0 + 7x_1, 4x_0 + 8x_1] \to [5x_0 + 9x_1, 6x_0 + 10x_1]$ \\
$[0, x_0 + x_1] \to [4x_0 + 8x_1, 5x_0 + 9x_1]$ \\
$[2x_0 + 4x_1, 3x_0 + 5x_1] \to [4x_0 + 8x_1, 5x_0 + 9x_1]$ \\
$[0, x_0 + 3x_1] \tilde\to [3x_0 + 5x_1, 4x_0 + 8x_1]$ \\
$[x_0 + 2x_1, 2x_0 + 4x_1] \to [3x_0 + 6x_1, 4x_0 + 8x_1]$ \\
$[x_0 + x_1, 2x_0 + 4x_1] \tilde\to [2x_0 + 4x_1, 3x_0 + 7x_1]$ \\
$[0, x_0 + 2x_1] \to [2x_0 + 4x_1, 3x_0 + 6x_1]$ \\
$[0, x_0 + 2x_1] \tilde\to [x_0 + 2x_1, 2x_0 + 4x_1]$ \\
\end{tabular} \\
\hline
Polynomial from counter & $0$ & \\
\hline
\end{tabular}
\end{adjustbox}
\caption {Continuous pseudogroups corresponding to each lw-face of the $\mathcal{LW_T}$ of $o9_{41176}$. Indeterminates $x_0, x_1$ correspond to the first and second vertex surfaces of each face respectively. Pairings presented with a straight arrow are orientation preserving while pairings with an arrow with a tilde are orientation reversing.}
\label{o9_41176_pseudogroups}
\end{table}

\begin{table}[h]
\begin{tabular}{l|l}
\hline
$\mathbb{X}_1 = \{x \in \mathbb{X}^2 | x_1 \geq 3x_0 \}$
& \begin{tabular}{l}
Pseudogroup acting on $[0, 2t_0 + t_1]$: \\
$[t_1, t_0 + t_1] \tilde\to [t_0 + t_1, 2t_0 + t_1]$ \\
$[0, t_1] \to [2t_0, 2t_0 + t_1]$ \\
$[0, t_0] \tilde\to [t_0, 2t_0]$ \\
\end{tabular} \\
\hline
$\mathbb{X}_2 = \{x \in \mathbb{X}^2 | 2x_0 \leq x_1 \leq 3x_0 \}$
& \begin{tabular}{l}
Pseudogroup acting on $[0, 2t_0 + 2t_1]$: \\
$[0, t_0 + t_1] \tilde\to [t_0 + t_1, 2t_0 + 2t_1]$ \\
$[2t_1, t_0 + 2t_1] \tilde\to [t_0 + 2t_1, 2t_0 + 2t_1]$ \\
$[0, t_1] \tilde\to [t_1, 2t_1]$ \\
\end{tabular} \\
\hline
$\mathbb{X}_3 = \{x \in \mathbb{X}^2 | \frac{3}{2}x_0 \leq x_1 \leq 2x_0 \}$
& \begin{tabular}{l}
Pseudogroup on $[0, 2t_0 + 2t_1]$: \\
$[0, t_0 + t_1] \tilde\to [t_0 + t_1, 2t_0 + 2t_1]$ \\
$[2t_0, 2t_0 + t_1] \tilde\to [2t_0 + t_1, 2t_0 + 2t_1]$ \\
$[0, t_0] \tilde\to [t_0, 2t_0]$ \\
\end{tabular} \\
\hline
$\mathbb{X}_4 = \{x \in \mathbb{X}^2 | x_0 \leq x_1 \leq \frac{3}{2}x_0 \}$
& \begin{tabular}{l}
Pseudogroup on $[0, t_0 + 3t_1]$: \\
$[0, t_0 + t_1] \to [2t_1, t_0 + 3t_1]$ \\
$[t_0 + t_1, t_0 + 2t_1] \tilde\to [t_0 + 2t_1, t_0 + 3t_1]$ \\
$[0, t_1] \tilde\to [t_1, 2t_1]$ \\
\end{tabular} \\
\hline
$\mathbb{X}_5 = \{x \in \mathbb{X}^2 | \frac{2}{3}x_0 \leq x_1 \leq x_0 \}$
& \begin{tabular}{l}
Pseudogroup on $[0, 3t_0 + t_1]$: \\
$[0, t_0 + t_1] \to [2t_0, 3t_0 + t_1]$ \\
$[t_0 + t_1, 2t_0 + t_1] \tilde\to [2t_0 + t_1, 3t_0 + t_1]$ \\
$[0, t_0] \tilde\to [t_0, 2t_0]$ \\
\end{tabular} \\
\hline
$\mathbb{X}_6 = \{x \in \mathbb{X}^2 | \frac{1}{2}x_0 \leq x_1 \leq \frac{2}{3}x_0 \}$
& \begin{tabular}{l}
Pseudogroup on $[0, 2t_0 + 2t_1]$: \\
$[0, t_0 + t_1] \tilde\to [t_0 + t_1, 2t_0 + 2t_1]$ \\
$[2t_1, t_0 + 2t_1] \tilde\to [t_0 + 2t_1, 2t_0 + 2t_1]$ \\
$[0, t_1] \tilde\to [t_1, 2t_1]$ \\
\end{tabular} \\
\hline
$\mathbb{X}_7 = \{x \in \mathbb{X}^2 | \frac{1}{3}x_0 \leq x_1 \leq \frac{1}{2}x_0 \}$
& \begin{tabular}{l}
Pseudogroup on $[0, 2t_0 + 2t_1]$: \\
$[0, t_0 + t_1] \tilde\to [t_0 + t_1, 2t_0 + 2t_1]$ \\
$[2t_0, 2t_0 + t_1] \tilde\to [2t_0 + t_1, 2t_0 + 2t_1]$ \\
$[0, t_0] \tilde\to [t_0, 2t_0]$ \\
\end{tabular} \\
\hline
$\mathbb{X}_8 = \{x \in \mathbb{X}^2 | x_1 \leq \frac{1}{3}x_0 \}$
& \begin{tabular}{l}
Pseudogroup on $[0, t_0 + 3t_1]$: \\
$[0, t_0 + t_1] \to [2t_1, t_0 + 3t_1]$ \\
$[t_0 + t_1, t_0 + 2t_1] \tilde\to [t_0 + 2t_1, t_0 + 3t_1]$ \\
$[0, t_1] \tilde\to [t_1, 2t_1]$ \\
\end{tabular} \\
\hline
\end{tabular}
\caption{The continuous pseudogroup corresponding to $F_0$ simplified further on 8 subspaces of $\mathbb{X}^2$.}
\label{f0_simplified}
\end{table}

Applying Algorithm~\ref{main_algorithm} we first obtained a set of continuous pseudogroups and polynomials which is presented in Table~\ref{o9_41176_pseudogroups}. The number of orbits was found as a polynomial except for the pseudogroup corresponding to face $F_0$ where there were polynomials $x_0 + x_1$ and $2x_1$ that are uncomparable. Since every lw-face of $\mathcal{LW_T}$ is 1-dimensional we further applied Algorithm~\ref{simplify_further}. The results for $F_0$ is presented in Table~\ref{f0_simplified}.    

\subsection{Proof of Theorem~\ref{main_thorem}}
We first introduce a common pattern seen in discrete pseudogroups. 

\begin{lemma}[\cite{lee2021essentialsurfacesexteriork13n586} Claim 4.2]
\label{gcd_pattern}
Let $u, v \in \mathbb{N}$. The number of orbits of the discrete pseudogroup 
\begin{align*}
& \{ f\colon [1, u] \to [u + 1, 2u], \\
& g\colon [2u + 1, 2u + v] \to [2u + v + 1, 2u + 2v], \\ 
& h\colon [1, u + v] \to [u + v + 1, 2u + 2v] \}
\end{align*}
acting on $[1, 2u + 2v]$ is $\gcd(u, v)$. $f, g, h$ are orientation reversing polynomial pairings.
\end{lemma}

\begin{figure}[h]
\begin{center}
\begin{tikzoverlay}[width=30mm]{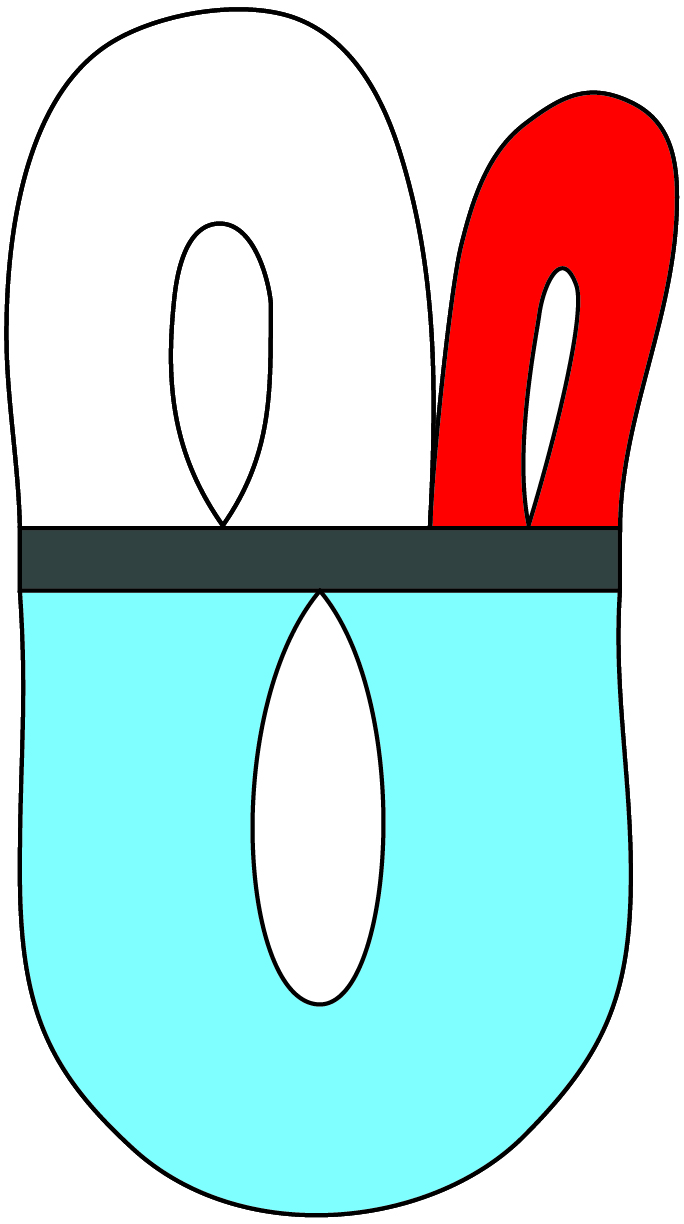}
\tikzstyle{every node}=[font=\small]
    \node[above] at (10,170) {$f$};
    \node[above,red] at (94,165) {$g$};
    \node[below,cyan] at (70,5) {$h$};
\end{tikzoverlay}
\end{center}
  \caption{Visualization of the pseudogroup $\{ f, g, h \}$. The thick interval in the middle represents the interval $[1, 2u+2v]$ and the pairings $f, g$ and $h$ are the bands attached to this interval.}
  \label{gcd_pg}
\end{figure}

\begin{lemma}
Let $u, v \in \mathbb{N}, u \neq v$. The number of orbits of the discrete pseudogroup 
\begin{align*}
& \{ f\colon [1, u] \to [u + 1, 2u], \\
& g \colon [v + 1, u + v] \to [u + v + 1, 2u + v], \\
& h \colon [1, v] \to [2u + 1, 2u + v] \}
\end{align*}
acting on $[1, 2u + v]$ is $\gcd(u, v)$. $f, g$ are orientation reversing polynomial pairings of width $u$ while $g$ is an orientation preserving pairing of width $v$. 
\end{lemma}

\begin{proof}
If $|h| = v < u = |f| = |g|$, transmit $h$ by $g$ to obtain the orientation reversing pairing $h' \colon [1, v] \to [v + 1, 2v]$. Then truncate $g$ by peeling off the rightmost interval $[2u + 1, 2u + v]$ to get the orientation reversing pairing $g' \colon [2v + 1, u + v] \to [u + v + 1, 2u]$. $\{ f, g', h'\}$ has the same structure as the discrete pseudogroup in Lemma~\ref{gcd_pattern} hence the number of orbits is $\gcd(|g'|, |h'|) = \gcd(u - v, v) = \gcd(u, v)$.

If $|h| = v > u = |f| = |g|$ we apply the following set of modifications to obtain a sequence of pseudogroups $\{ \{f_0, g_0, h_0 \}, \{f_1, g_1, h_1 \}, ..., \{f_N, g_N, h_N \} \}$ that starts with $\{f_0, g_0, h_0 \} = \{f, g, h \}$. For $0 \le i < N$, $|h_i| > |f_i| = |g_i|$. The procedure ends when for $\{f_N, g_N, h_N \}$, $|h_N| < |f_N| = |g_N|$.   

\begin{enumerate}
\item Let $f_i \colon [1, u_i] \to [u_i + 1, 2u_i], g_i \colon [v_i + 1, u_i + v_i] \to [u_i + v_i + 1, 2u_i + v_i], h \colon [1, v_i] \to [2u_i + 1, 2u + v_i]$. $f_i, g_i$ are orientation reversing, $h_i$ is orientation preserving and $u_i < v_i$.
\item Set $f_{i+1} = f_i$. 
\item The range of $g_i$ lies in the range of $h_i$. Take the orientation reversing pairing $h_i \circ g_i \colon [v_i + 1, u_i + v_i] \to [v_i - u_i + 1, v_i]$. Replace $g_i$ with $g_{i+1} \colon [v_i - u_i + 1, v_i] \to [v_i + 1, u_i + v_i]$ (we switch the domain and range of $h_i \circ g_i$ so that the domain lies to the left of range).
\item Truncate $h_i$ by peeling off the interval $[u_i + v_i + 1, 2u_i + v_i]$. Replace $h_i$ with $h_{i+1} \colon [1, v_i - u_i] \to [2u_i + 1, u_i + v_i]$.
\end{enumerate}

Note that for all $i$, $|f_i| = |g_i| = u$ and $|h_i| = v - iu$. Since $v$ is finite the series of modifications terminates in a finite number of steps. Apply the modifications for the $|h| = v < u = |f| = |g|$ case to $\{f_N, g_N, h_N \}$ to find the number of orbits $\gcd(|g_N|, |h_N|) = \gcd(u - (v - Nu), v - Nu) = \gcd(u, v)$.    
\end{proof}

These patterns of discrete pseudogroups can be naturally extended to continuous pseudogroups.

\begin{corollary}
\label{gcd_pattern_conti}
The continuous pseudogroup 
\begin{align*}
& \{ f\colon [0, x_1] \to [x_1, 2x_1], \\
& g\colon [2x_1, 2x_1 + x_2] \to [2x_1 + x_2, 2x_1 + 2x_2], \\ 
& h\colon [0, x_1 + x_2] \to [x_1 + x_2, 2x_1 + 2x_2] \}
\end{align*}
acting on $[0, 2x_1 + 2x_2]$ where $f, g, h$ are orientation reversing and the continuous pseudogroup
\begin{align*}
& \{ l \colon [0, x_1] \to [x_1, 2x_1], \\
& m \colon [x_2, x_1 + x_2] \to [x_1 + x_2, 2x_1 + x_2], \\
& n \colon [0, x_2] \to [2x_1, 2x_1 + x_2] \}
\end{align*}
acting on $[0, 2x_1 + x_2]$ where $f, g$ are orientation reversing and $h$ is orientation preserving have $\gcd(x_1, x_2)$ orbits.
\end{corollary}

It was checked that for each lw-face $F_i$ of $\mathcal{LW_T}$ with endpoints $N_{i_1}, N_{i_2}$, $\{ \overrightarrow{N_{i_1}}, \overrightarrow{N_{i_2}} \}$ is a Hilbert basis for the convex cone over $F_i$. Hence all normal surfaces in $o9_{41176}$ are of the form $uN_{i_1} + vN_{i_2}$ for $u, v \in \mathbb{N} \cup \{0\}$ where $N_{i_1}, N_{i_2}$ that are the vertex surfaces of some $F_i$ in $\mathcal{LW_T}$. 

We observe the count of connected surfaces for the interior of each lw-face to find $\tilde{a}_M(n) = a_M(n + 1)$ of $M = o9_{41176}$. There are $5$ vertex surfaces $N_0, N_8, N_{10}, N_{11}, N_{13}$ of genus $2$ and one vertex surface $N_{15}$ of genus $3$. All normal surfaces carried by $F_2$, $x_0 N_{13} + x_1 N_{15}$ have $x_0 + x_1$ components. Hence there are no connected surfaces carried by the interior $F_2$. The same applies to surfaces carried by $F_3, F_4$.

All normal surfaces carried by $F_1$, $x_0 N_{10} + x_1 N_{15}$ has $x_1$ components. Hence $x_0 N_{10} + x_1 N_{15}$ is connected if and only if $x_1 = 1$. Since $N_{10}$ is a surface of genus $2$ and $N_{15}$ is a surface of genus $3$, $x_0 N_{10} + N_{15}$ is a connected surface of genus $x_0 + 3$, $\chi(x_0 N_{10} + N_{15}) = -2x_0  - 4$. Thus, there is exactly one connected surface $x_0 N_{10} + N_{15} (x_0 \neq 0)$ for every genus larger than $3$ carried in the interior of $F_1$. 

\clearpage

The number of components of all normal surfaces carried by $F_0$, $x_0 N_8 + x_1 N_{10}$, are equal to the number of orbits of each of the continuous pseudogroups in Table~\ref{f0_simplified} on subsets $\mathbb{X}_i$ of $\{ (x_0, x_1)|x_0 \geq 0, x_1 \geq 0 \}$. On $\mathbb{X}_2, \mathbb{X}_3, \mathbb{X}_6, \mathbb{X}_7$ the continuous pseudogroups are $\{f, g, h\}$ and on $\mathbb{X}_1$ the continuous pseudogroup is $\{ l, m, n \}$ defined in Corollary~\ref{gcd_pattern_conti}. Pseudogroups on $\mathbb{X}_4, \mathbb{X}_5, \mathbb{X}_6$ can be obtained as a linear transformation of $\{ l, m, n \}$. Hence on every $\mathbb{X}_i$ the number of orbits is $\gcd(t_0, t_1) = \gcd(x_0, x_1)$. Since $N_8$ and $N_{10}$ are surfaces of genus $2$, surfaces $x_0 N_8 + x_1 N_{10}$ with Euler characteristic $-2n$ correspond to lattice points in $\mathbb{N}^2$ on the line $x + y = n$. $x_0 N_8 + x_1 N_{10}$ is connected if and only if $\gcd(x_0, x_1) = 1$, thus there are $\phi(n)$ connected surfaces for every genus $n + 1 (n \ge 1)$.

In sum, $\tilde{a}_M(n) = 5$ if $n = 2$ (vertex surfaces $N_0, N_8, N_{10}, N_{11}, N_{13}$), $\tilde{a}_M(n) = \phi(n) + 1$ if $n = 3$ (vertex surface $N_{15}$ and connected surfaces $x_0 N_8 + x_1 N_{10}$) and $\tilde{a}_M(n) = \phi(n) + 1$ if $n > 3$ (connected surfaces $x_0 N_{10} + N_{15}$ and $x_0 N_8 + x_1 N_{10}$).

\section{AI Declaration Statement}
No AI tools were used in conducting this research or writing this manuscript and associated code~\cite{DVN/O3QTIQ_2026}. 

\bibliographystyle{plainurl}
\bibliography{bib}
\end{document}